\documentclass[11pt]{article}
\usepackage{geometry}
\usepackage[english]{babel}
\usepackage{longtable, tabularx, booktabs}
\usepackage{amsmath, amsthm, amsfonts, amscd,epsfig,lineno,amssymb, bbm, empheq}
\usepackage{enumitem, cellspace, float, lscape, extarrows}
\usepackage{graphicx, hyperref, cleveref}
\usepackage{fancyhdr, setspace, verbatim, babel}
\usepackage{multirow}
\usepackage{cite,epic}
\usepackage{adjustbox,makecell,float}
\usepackage[table]{xcolor}

\newtheorem{thm}{Theorem}[section]
\newtheorem{lemma}{Lemma}[section]
\newtheorem{defi}{Definition}[section]

\newtheorem{con}{Construction}[section]

\crefname{lemma}{Lemma}{Lemmas}
\crefname{defi}{Definition}{Definitions}
\crefname{col}{Corollary}{Corollaries}
\crefname{thm}{Theorem}{Theorems}
\crefname{example}{Example}{Examples}
\crefname{problem}{Problem}{Problems}
\crefname{table}{Table}{Tables}
\crefname{pro}{Proposition}{Propositions}

\newlength{\qlscolwidth}

\newcolumntype{M}{>{$}c<{$}}
\newcolumntype{N}{>{$}X<{$}}

\usepackage{caption}
\newcount\refno
\usepackage{cite}
\numberwithin{equation}{section}
\title{Complex equiangular tight frames from group divisible $T_k$-designs}
\author{\footnotesize Yiwen Zhang, Haitao Cao\footnote{Corresponding author. \; E-mail address: caohaitao@njnu.edu.cn.  }\\
\scriptsize School of Mathematical Sciences, Ministry of Education Key Laboratory for NSLSCS,\\
\scriptsize Nanjing Normal University, Nanjing 210023, China}
\date{}
\begin{document}
\baselineskip=0.6cm
\maketitle
\begin{abstract}
An equiangular tight frame (ETF) is an optimal packing of lines in Hilbert space. In this paper, we obtain some new complex ETFs using group divisible $T_k$-designs and establish an asymptotic existence result using graph decompositions. Our construction yields an infinite family
of counterexamples to a conjecture of Fickus and Jasper concerning the
existence of complex ETFs. \\
\textbf{Keywords:}  equiangular tight frames, group divisible designs, graph decomposition.
\end{abstract}
\section{Introduction}

An equiangular tight frame is an optimal packing of lines in Hilbert space and has significant applications in quantum information theory \cite{R2004,Zauner99}, erasure-robust coding \cite{HP2004}, wireless communication \cite{SH2003}, and digital fingerprinting \cite{MQKF2013}. Let $N\geq d$, and let $\{\Phi_n\}_{n=1}^N$ be a finite sequence of nonzero vectors in the $d$-dimensional Hilbert space $\mathcal{H}_d$. For any $x\in \mathcal{H}_d$, define the \textit{norm} $\|x \|=\sqrt{\langle x,x\rangle}=\sqrt{x^*x}$, where $x^*$ is the conjugate transpose of $x$.
The \textit{coherence} of the sequence $\{\Phi_n\}_{n=1}^N$ is defined as
$
\max\limits_{n_1\neq n_2} \frac{|\langle\Phi_{n_1},\Phi_{n_2}\rangle|}{\|\Phi_{n_1}\| \|\Phi_{n_2}\|}.
$
A lower bound on the coherence of such a sequence is the Welch bound \cite{welch}: for any $N>1$,
\begin{equation}
\max_{n_1\neq n_2} \frac{|\langle \Phi_{n_1},\Phi_{n_2}\rangle|}{\|\Phi_{n_1}\| \|\Phi_{n_2}\|}\geq \sqrt{\frac{N-d}{d(N-1)}}.
\end{equation}
It is well known that a set of nonzero equal-norm vectors $\{\Phi_n\}_{n=1}^N$ in $\mathcal{H}_d$ achieves equality in the Welch bound if and only if the vectors form an equiangular tight frame for $\mathcal{H}_d$, denoted by ETF$(d,N)$.

Let $\Phi=(\Phi_1,\Phi_2,\dots,\Phi_N)$ be a matrix whose columns form an ETF$(d,N)$ for their span $\mathcal H_d$. Then $d=\operatorname{rank}(\Phi)$, $|\langle\Phi_n,\Phi_{n'}\rangle|^2=\frac{(N-d)\|\Phi_n\|^4}{d(N-1)}$ for all $1\le n<n'\le N$, and $\Phi\Phi^*=\frac{N\|\Phi_n\|^2}{d} \Pi$ for every $1\le n\le N$, where $\Pi$ is an orthogonal projection matrix onto $\mathcal{H}_d$ \cite{FM21}.

Despite extensive research on ETFs, their existence remains unresolved for many parameter pairs $(d,N)$. One of the best-known conjectures in this area is Zauner's conjecture, which predicts the existence of an ETF$(d,d^2)$ for every integer $d\geq2$. For a survey of ETF constructions and tables of existence results up to June 2016, we refer the reader to \cite{FM15}.

Subsequent constructions include those based on group divisible designs by Fickus and Jasper \cite{FJ19} and mutually unbiased ETFs by Fickus and Mayo \cite{FM21}. More recently, further progress has been made on the existence of ETFs with parameters $(d,2d)$ \cite{IJM2024,FI2025,Glazyrin2026} and $(d,d^2)$ \cite{ABGHM2022,BGM2025}.

Group divisible designs have proved useful in constructing ETFs. A natural question is whether additional structure on the blocks of such designs can be exploited to obtain ETFs with further parameter pairs. In this paper, we use group divisible $T_k$-designs to obtain some new ETFs, where $T_k$ is the triangular graph on $\frac{k(k-1)}{2}$ vertices. The key observation is that $T_k$ admits a decomposition into $k$ $K_{k-1}$s, with each vertex belonging to exactly two of them. This property enables us to introduce suitable linear dependencies among the rows of the resulting matrix and hence control its rank. Our main results are as follows.

\begin{thm}\label{thm:1.1}
For $q=2^\alpha$ with an integer $\alpha\ge 1$, there exist complex ETFs with the following parameters $(d,N)$:
\begin{itemize}
\item[(i)] $(d,N)=\left(q^2+1,\dfrac{(q+2)(q^2+1)}{2}\right)$;
\item[(ii)] $(d,N)=\left((q^2-q+1)(q^4-q^3+q+1),\dfrac{(q^3+2)(q^4-q^3+q+1)}{2}\right)$;
\item[(iii)] $(d,N)=\left(\dfrac{q^{2m+2}-1}{q^2-1},\dfrac{(q^{m+1}+q-2)(q^{m+1}+1)}{2(q-1)}\right)$ for every integer $m>1$; and
\item[(iv)] $(d,N)=\left((q+1)^{a-1}((q-1)(q+1)^a+2),\dfrac{((q+1)^a+1)((q-1)(q+1)^a+2)}{2}\right)$ where $a>1$ is an integer and $q+1$ is a prime power.
\end{itemize}
\end{thm}

\begin{thm}\label{thm:2}
There exists an ETF$(\frac{u(3u+2)}{5},\frac{(u+1)(3u+2)}{2})$ for any $u\equiv 1,5\pmod{20}$.
\end{thm}

\begin{thm}\label{thm:ae}
For any fixed integer $k\geq 3$, there exists a constant $u_0(k)$ such that for every odd integer  $u\geq u_0(k)$ satisfying $\frac{(k-2)u(u-1)}{k(k-1)}\in \mathbb{Z}$, there exists a complex ETF$(\frac{u((k-2)u+2)}{k},\allowbreak \frac{(u+1)((k-2)u+2)}{2})$.
\end{thm}

We also construct a complex ETF$(66,352)$. Moreover, our construction yields an infinite family of counterexamples to a conjecture of Fickus and Jasper \cite[Conjecture~5.1]{FJ19} concerning the existence of complex ETFs.
\section{ETFs from $T_k$-GDDs}

  The vertex and edge sets of a graph $G$ are denoted by $V(G)$ and $E(G)$, respectively.

\begin{defi}
Let $\mathcal{V}$ be a set of $v$ points, and let
$\mathcal{G}=\{G_1,G_2,\dots,G_u\}$ be a partition of
$\mathcal{V}$ into $u\ge2$ nonempty groups, where
$g_i=|G_i|$ for $1\le i\le u$ and $v=\sum_{i=1}^ug_i$.
Let $G$ be a graph and $\Gamma$ the complete multipartite graph with $V(\Gamma)=\mathcal{V}$ and parts $G_1,G_2,\dots,G_u$.
A group divisible $G$-design of type
$(g_1,g_2,\ldots,g_u)$, denoted by
$G$-GDD$(g_1,g_2,\dots,g_u)$, is a triple $(\mathcal{V},\mathcal{G},\mathcal{B})$ in which $\mathcal{B}$ is a family of subgraphs of $\Gamma$, each isomorphic to $G$, whose edge sets partition $E(\Gamma)$. The members of $\mathcal{B}$ are called blocks.
\end{defi}

A $G$-GDD$(g_1,g_2,\dots,g_u)$ is also denoted by $G$-GDD$(g_1^{a_1}g_2^{a_2}\cdots g_s^{a_s})$ if there are $a_i$ groups of size $g_i$ for $1\le i\le s$. We write $k$-GDD for $K_k$-GDD, where $K_k$ is the complete graph on $k$ vertices. For a finite set $X$, let $K(X)$ denote the complete graph with vertex set $X$.


\begin{lemma}{\rm(\cite{Chan2010})}\label{lemma:ne}
Let $G$ be a simple graph with at least one edge, and let $D$ be the greatest common divisor of its vertex degrees. Necessary conditions for the existence of a $G$-GDD$(g^u)$ are \begin{equation}
g^2u(u-1)\equiv 0\pmod{2|E(G)|},~~g(u-1)\equiv 0\pmod{D}.
\end{equation}
\end{lemma}

Let $k\ge 3$. The {\it triangular graph} $T_k$ is the graph whose vertices are the $2$-element subsets of a $k$-element set and in which two vertices are adjacent whenever they meet in exactly one element. Note that $T_k$ is a regular graph with vertex degree $2k-4$, and $T_k$ can be partitioned into $k$ $K_{k-1}$s, with each vertex in exactly two of them \cite{MR1990}. Thus, decomposing each $T_k$ in a $T_k$-GDD in this way yields a $(k-1)$-GDD of the same type.

Let $(\mathcal{V},\mathcal{G},\mathcal{B})$ be a $k$-GDD$(g_1^{a_1}g_2^{a_2}\cdots g_s^{a_s})$ with $\mathcal{V}=\{x_1,x_2,\dots,x_{v}\}$ and $\mathcal{B}=\{B_1,B_2,\dots, B_{b}\}$. The {\it incidence matrix} of $(\mathcal{V},\mathcal{G},\mathcal{B})$ is the $b\times v$ $\{0,1\}$-matrix $M=(m_{i,j})$ with
$m_{i,j}=1$ if $x_j\in V(B_i)$ and $0$ otherwise.
Index the rows by the blocks $B_1,B_2,\dots, B_{b}$ and the columns by the vertices $x_1,x_2,\dots,x_{v}$ and let $M_y$ denote the column indexed by the vertex $y$.
 For a fixed vertex $y$ occurring in $r_y$ blocks $B_{y_1},B_{y_2},\dots,B_{y_{r_y}}$, $y_1<y_2<\dots<y_{r_y}$, define the $b\times r_y$ $\{0,1\}$-matrix $\mathbf{E}_y$ whose $t$-th column is the standard basis column vector $e_{y_t}\in \mathbb{C}^{b}$, with its unique nonzero entry in coordinate $y_t$, $1\le t\le r_y$. Then the columns of $\mathbf{E}_y$ sum to $M_y$. The proof of the following lemma is similar to that of \cite[Lemma~2.4]{FJ19}.

\begin{lemma}\label{lemma:Ev}
Let $x$ and $y$ be two vertices of a $k$-GDD, contained in $r_x$ and $r_y$ blocks, respectively. Then
\begin{equation}
\mathbf{E}_{x}^{*}\mathbf{E}_{y}=
\begin{cases}
\mathbf{I}_{r_x}, & x=y,\\
\mathbf{0}_{r_x \times r_y}, & \text{$x\neq y$ and $x,y$ belong to the same group},\\
\delta_{i}\eta_{j}^{*}, & \text{$x$ and $y$ belong to different groups},
\end{cases}
\end{equation}
where the index pair $(i,j)$ in the third case is uniquely determined by the condition that the $i$-th column of $\mathbf{E}_x$ and the $j$-th column of $\mathbf{E}_y$ correspond to the unique common block containing both $x$ and $y$, i.e., $\mathbf{E}_x\delta_i=\mathbf{E}_y\eta_j$. Here $\delta_{i}\in\mathbb{C}^{r_x}$ and $\eta_{j}\in\mathbb{C}^{r_y}$ denote the $i$-th and $j$-th standard basis column vectors, respectively.
\end{lemma}

\begin{con}\label{con:1}
 If there exists a $T_k$-GDD$((k-2)^u)$, then there exists an ETF$(\frac{u((k-2)u+2)}{k},\allowbreak \frac{(u+1)((k-2)u+2)}{2})$. Furthermore, if there exists a real Hadamard
 matrix of order $\frac{u+1}{2}$, then the ETF can be taken to be real.
\end{con}

\begin{proof}

Let $\Gamma$ be the complete multipartite graph with $V(\Gamma)=\mathcal{V}$ and parts $G_1,G_2,\dots,G_u$, $|G_i|=k-2$, $1\le i\le u$.
Suppose $(\mathcal{V},\mathcal{G},\mathcal{A})$ is a $T_k$-GDD$((k-2)^u)$ with $\mathcal{G}=\{G_i:1\le i\le u\}$.

By \cref{lemma:ne} we have  $(k-2)(u-1)\equiv 0\pmod{2k-4}$, so $u\equiv 1\pmod2$. Since $|E(T_k)|=\frac{k(k-1)(k-2)}{2}$ and $|E(\Gamma)|=\frac{(k-2)^2u(u-1)}{2}$, then there are $t=\frac{(k-2)u(u-1)}{k(k-1)}$ blocks in the $T_k$-GDD, denoted by $A_1,A_2,\dots,A_t$.
For any $1\le i\le t$, $A_i$ can be decomposed into $k$ $K_{k-1}$s, denoted by $B_{i1},B_{i2},\dots,B_{ik}$.

Take a new vertex $\infty$ and let $\mathcal{G}_1=\{{G_u\cup\{\infty\}\}\cup\{\{x\}:x\in \mathcal{V}\setminus G_u\}}$.
Set $\mathcal{B}_1=\{B_{ij}:1\le i\le t,1\le j\le k\}\cup \{K(G_i\cup\{\infty\})|1\le i\le u-1\}$. Then $(\mathcal{V}\cup \{\infty\},\mathcal{G}_1,\mathcal{B}_1)$ is a $(k-1)$-GDD$(1^{(k-2)(u-1)}(k-1)^1)$.


Let $b=tk+u-1$ and let $M$ be the incidence matrix of the above $(k-1)$-GDD. Index the rows of $M$ by the blocks of $\mathcal B_1$ in the following order:
\[
K(G_1\cup\{\infty\}),\dots,K(G_{u-1}\cup\{\infty\}),
B_{11},\dots,B_{1k},B_{21},\dots,B_{2k},\dots,B_{t1},\dots,B_{tk}.
\]
For each $x\in\mathcal{V}\cup\{\infty\}$,  if $x\in G_u\cup\{\infty\}$, $\mathbf{E}_x\in \mathbb{C}^{b\times (u-1)}$; otherwise, $\mathbf{E}_x\in \mathbb{C}^{b\times u}$.

Let $H$ be a standardized possibly-complex Hadamard matrix of order $\frac{u+1}{2}$. For $1\le i\le \frac{u+1}{2}$, let $H_i$ be the $i$-th row of $H$, where $H_1=\mathbf{1}$.
Let $B$ be the matrix obtained from $H$ by deleting its first row. Define $W=(W_1,W_2,\dots,W_{u+1})=\begin{pmatrix}
B& B\\
B& -B
\end{pmatrix}\in \mathbb{C}^{(u-1)\times (u+1)}$. Then $\langle W_i,W_{i'}\rangle\in\{0,-2\}$ for $1\le i<i'\le u+1$. Define $\widetilde{L}=(\widetilde{L}_1,\widetilde{L}_2,\dots,\widetilde{L}_{\frac{u+1}{2}})\in \mathbb{C}^{(u-1)\times \frac{u+1}{2}}$ such that for $2\leq i\leq\frac{u+1}{2}$, rows $2i-3$ and $2i-2$ of $\widetilde L$ are $H_i$ and $-H_i$, respectively. Thus $\langle\widetilde{L}_i,\widetilde{L}_{i'}\rangle=-2$. Let $L=\begin{pmatrix}
\mathbf{1}\\
\widetilde{L}
\end{pmatrix}=(L_1,L_2,\dots,L_{\frac{u+1}{2}})\in\mathbb{C}^{u\times\frac{u+1}{2}}$ be the matrix obtained
by inserting a row of ones above the first row of $\widetilde L$. Thus $\langle L_i,L_{i'}\rangle=-1$ for $1\le i<i'\le\frac{u+1}{2}$.


Define $\Phi_x=\begin{pmatrix}
\mathbf{0}\\
\mathbf{E}_xL
\end{pmatrix}$ for $x\in \mathcal{V}\setminus G_u$;  $\Phi_{\infty}=\begin{pmatrix}
\mathbf{1}\\
\mathbf{E}_{\infty}W
\end{pmatrix}$; and $\Phi_{x}=\begin{pmatrix}
\mathbf{1}\\
\mathbf{E}_{x}\widetilde{L}
\end{pmatrix}$ for $x\in G_u$. Let $\Phi=(\Phi_x)_{x\in\mathcal{V}\cup\{\infty\}}$.
The number of columns is $N=\frac{u+1}{2}\times (k-2)(u-1)+(u+1)+\frac{u+1}{2}\times (k-2)=\frac{(u+1)((k-2)u+2)}{2}$. The number of rows is $b+1=\frac{((k-2)u+1)u}{k-1}$.

We first verify that all columns have the same norm. Let $\eta$ be the $i$-th column of $\Phi_x$. If $x\in \mathcal{V}\setminus G_u$, $\|\eta\|^2=\langle\mathbf{E}_x L_i,\mathbf{E}_x L_i\rangle=u$. If $x\in G_u$, $\|\eta\|^2=1+\langle\mathbf{E}_x\widetilde{L}_i, \mathbf{E}_x\widetilde{L}_i\rangle=u$. If $x=\infty$, $\|\eta \|^2=1+\langle\mathbf{E}_{\infty} W_i,\mathbf{E}_{\infty} W_i\rangle=u$.

We next prove that, for any two distinct columns $\Phi_{n_1}$ and $\Phi_{n_2}$ of $\Phi$, $|\langle\Phi_{n_1},\Phi_{n_2}\rangle|$ is constant. Suppose $\Phi_{n_1}$ and $\Phi_{n_2}$ are the $i$-th column of $\Phi_x$ and the $i'$-th column of $\Phi_y$,
respectively.
\begin{enumerate}
\item[(1)] If $x=y\in\mathcal{V}\setminus G_u$, then $i\neq i'$ and
$$
|\langle\Phi_{n_1},\Phi_{n_2}\rangle|
=|\langle\mathbf{E}_xL_i,\mathbf{E}_xL_{i'}\rangle|
=|\langle L_i,L_{i'}\rangle|
=|-1|=1.
$$

\item[(2)] If $x=y\in G_u$, then $i\neq i'$ and
$$
|\langle\Phi_{n_1},\Phi_{n_2}\rangle|
=|1+\langle\mathbf{E}_x\widetilde{L}_i,
\mathbf{E}_x\widetilde{L}_{i'}\rangle|
=|1+\langle\widetilde{L}_i,\widetilde{L}_{i'}\rangle|
=|1-2|=1.
$$

\item[(3)] If $x=y=\infty$, then $i\neq i'$ and
$$
|\langle\Phi_{n_1},\Phi_{n_2}\rangle|
=|1+\langle\mathbf{E}_{\infty}W_i,
\mathbf{E}_{\infty}W_{i'}\rangle|
=|1+\langle W_i,W_{i'}\rangle|=1,
$$
since $\langle W_i,W_{i'}\rangle\in\{0,-2\}$.

\item[(4)] If $x,y\in G_u$ and $x\neq y$, then
$\mathbf{E}_x^*\mathbf{E}_y=\mathbf{0}$. Thus
$$
|\langle\Phi_{n_1},\Phi_{n_2}\rangle|
=|1+\langle\mathbf{E}_x\widetilde{L}_i,
\mathbf{E}_y\widetilde{L}_{i'}\rangle|
=|1+0|=1.
$$

\item[(5)] If $x\in G_u$ and $y=\infty$, then
$\mathbf{E}_x^*\mathbf{E}_{\infty}=\mathbf{0}$. Thus
$$
|\langle\Phi_{n_1},\Phi_{n_2}\rangle|
=|1+\langle\mathbf{E}_x\widetilde{L}_i,
\mathbf{E}_{\infty}W_{i'}\rangle|
=|1+0|=1.
$$

\item[(6)] If $x$ and $y$ belong to different groups of
$\mathcal{G}_1$, we may assume that
$x\in\mathcal{V}\setminus G_u$. By \cref{lemma:Ev},
$\mathbf{E}_x^*\mathbf{E}_y$ has exactly one nonzero entry $1$. Since the first row of $\Phi_x$ is zero and all entries of $L$, $\widetilde{L}$ and $W$ have modulus $1$, $|\langle\Phi_{n_1},\Phi_{n_2}\rangle|=|0+1|=1$.
\end{enumerate}


 Finally, we show $\Phi$ achieves equality in the Welch bound, namely $\operatorname{rank}(\Phi)=\frac{u((k-2)u+2)}{k}$. The Welch bound gives $\operatorname{rank}(\Phi)\geq \frac{u((k-2)u+2)}{k}$, so it suffices to prove $\operatorname{rank}(\Phi)\le \frac{u((k-2)u+2)}{k}$.

For $1\le i\le t$ and $1\le j\le k$, let $R_{ij}$ denote the row of $\Phi$ indexed by $B_{ij}$.
For each $x\in\mathcal{V}\cup\{\infty\}$, let $R_{ij}(x)$ denote the row of $\Phi_x$ indexed by $B_{ij}$. Fix $1\le i\le t$. Since $\infty\notin V(B_{ij})$ for any $1\le j\le k$, we have $R_{ij}(\infty)=\mathbf{0}$ for all $1\le j\le k$. Similarly, if $x\in\mathcal{V}\setminus V(A_i)$, then $R_{ij}(x)=\mathbf{0}$ for all $1\le j\le k$.

For $x\in V(A_i)$, since every vertex of $A_i$ belongs to exactly two vertex sets of the $K_{k-1}$s in its decomposition, exactly two of the blocks $B_{i1},\dots,B_{ik}$ contain $x$, say $B_{ip}$ and $B_{iq}$, where $1\le p<q\le k$. By the column order of $\mathbf{E}_x$ and the definitions of $L$ and $\tilde L$, we have $R_{ip}(x)=-R_{iq}(x)$ and $R_{ij}(x)=\mathbf{0}$ for $j\notin\{p,q\}$. So
$
\sum_{j=1}^{k}R_{ij}(x)=R_{ip}(x)+R_{iq}(x)=\mathbf{0}.
$

Consequently, for any $x\in \mathcal{V}\cup\{\infty\}$ and any $1\le i\le t$, $\sum_{j=1}^{k}R_{ij}(x)=\mathbf{0}$ , i.e. $\sum_{j=1}^{k}R_{ij}=\mathbf{0}, 1\le i\le t.$
These $t$ relations are linearly independent since no row of $\Phi$ occurs in more than one of them. Hence
$
\operatorname{rank}(\Phi)\le b+1-t=\frac{u((k-2)u+2)}{k}.
$
Therefore, $\Phi$ achieves equality in the Welch bound. If $H$ is real, then so is $\Phi$.
\end{proof}

\begin{lemma}\label{lemma:3.1}
Let $q=2^\alpha$ with an integer $\alpha\ge 1$. There exists a $T_{q+1}$-GDD$((q-1)^{q+1})$.
\end{lemma}
\begin{proof}
Let $\mathbb{F}_q$ be the finite field of order $q$ and let $\mathcal{V}=\mathbb{F}_q\times\mathbb{F}_q$. For $a,b,c\in\mathbb{F}_q$, define the vertex sets $B_{a,b}=\{(x,y)\in\mathcal{V}\mid y=ax+b\}$ and $B_{\infty,c}=\{(c,y)\mid y\in\mathbb{F}_q\}$. Since $(0,0)\in B_{a,0}$ for every $a\in\mathbb{F}_q\cup\{\infty\}$, let $\mathcal{G}=\{B_{a,0}\setminus\{(0,0)\}\mid a\in\mathbb{F}_q\cup\{\infty\}\}$ and $\mathcal{B}=\{K(B_{a,b})\mid a\in\mathbb{F}_q\cup\{\infty\},\,b\in\mathbb{F}_q^*\}$. Then $(\mathcal{V}\setminus\{(0,0)\},\mathcal{G},\mathcal{B})$ gives a $q$-GDD$((q-1)^{q+1})$ \cite{S}. We now partition $\mathcal{B}$ into families of $q+1$ blocks whose union in each family is isomorphic to $T_{q+1}$.

Because the characteristic of $\mathbb{F}_q$ is $2$, the map $a\mapsto a^2+a$ is not injective. Hence there exists $\delta\neq 0$ such that $f(t)=t^2+t+\delta\neq 0$ for every $t\in \mathbb{F}_q$. For any $s\in \mathbb{F}_q^*$, let $\mathcal{C}_s=\{K(B_{a,sf(a)})|a\in \mathbb{F}_q\}\cup \{K(B_{\infty,s})\}$. If $B_{a_1,sf(a_1)}=B_{a_2,sf(a_2)}$ for $a_1\neq a_2$, then $a_1x+sf(a_1)=a_2x+sf(a_2)$ for $x\in \mathbb{F}_q$. Substituting $x=0$ and $x=1$ gives $a_1=a_2$, a contradiction. Moreover, $B_{\infty,s}$ is different from $B_{a,sf(a)}$ for any $a\in \mathbb{F}_q$. Thus $|\mathcal{C}_s|=q+1$. The families $\mathcal{C}_s$, $s\in \mathbb{F}_q^*$, are pairwise disjoint because if $s\neq s'$, $sf(a)\neq s'f(a)$ for any $a$ and $B_{a,b}$ is different from $B_{a',b'}$ if $a\neq a'$. Each $\mathcal{C}_s$ contains $q+1$ blocks, so $\{\mathcal{C}_s|s\in \mathbb{F}_q^*\}$ partitions $\mathcal{B}$.

For any distinct $a,a'\in\mathbb{F}_q$, the equation $ax+sf(a)=a'x+sf(a')$ has a unique solution since $a\neq a'$. Hence $|B_{a,sf(a)}\cap B_{a',sf(a')}|=1$. Moreover, for each $a\in\mathbb F_q$, we have $B_{a,sf(a)}\cap B_{\infty,s}=\{(s,as+sf(a))\}$. Thus $|V(K(B))\cap V(K(B'))|=1$ for any two distinct blocks $K(B),K(B')\in\mathcal{C}_s$.

For each $s\in\mathbb{F}_q^*$, let $A_s=\bigcup\limits_{K(B)\in\mathcal{C}_s}K(B)$. It remains to show that $A_s$ is isomorphic to $T_{q+1}$.
Fix $s\in\mathbb{F}_q^*$. We show that every vertex of $A_s$ belongs to exactly two blocks in $\mathcal C_s$. For any $(x,y)\in B_{a,sf(a)}$, we have $sa^2+(x+s)a+y+s\delta=0$. If $x\neq s$, the equation has exactly two distinct roots $a$ and $a+\frac{x+s}{s}$. If $x=s$, the equation has a unique root since squaring is a permutation of $\mathbb F_q$, and $B_{\infty,s}$ also contains $(x,y)$.

Let $\binom{\mathbb{F}_q\cup\{\infty\}}{2}$ be the set of all 2-element subsets of set $\mathbb{F}_q\cup\{\infty\}$. $V(A_s)=\{B_{a,sf(a)}\mid a\in \mathbb{F}_q\}\cup \{B_{\infty,s}\}$. Define $\varphi:V(A_s)\longrightarrow\binom{\mathbb{F}_q\cup\{\infty\}}{2}$ by $$\varphi((x,y))=\begin{cases}
\{a,\infty\},& \text{$x=s$},\\
\{a,a+\frac{x+s}{s}\},&  \text{$x\neq s$},
\end{cases}$$
where $a$ satisfies $sa^2+(x+s)a+y+s\delta=0$. Thus $\varphi(P)$ gives the indices of the two blocks containing $P$. Since any two distinct blocks share exactly one vertex, $\varphi$ is bijective. As each block is complete, distinct vertices $P,Q$ are adjacent in $A_s$ if and only if they share a block, i.e., if and only if $|\varphi(P)\cap\varphi(Q)|=1$. Thus $A_s\cong T_{q+1}$, and $\{A_s:s\in\mathbb{F}_q^*\}$ is the block family of the required $T_{q+1}$-GDD$((q-1)^{q+1})$.
\end{proof}

\begin{lemma}\label{lemma:3.2}
If a $T_k$-GDD$(g^u)$ and a
$u$-GDD$(1^v)$ exist, then a $T_k$-GDD$(g^v)$ exists.
\end{lemma}
\begin{proof}
Let $(\mathcal{V}_1,\mathcal{G}_1,\mathcal{B}_1)$   and $(\mathcal{V}_2,\mathcal{G}_2,\mathcal{B}_2)$ be a $T_k$-GDD$(g^u)$ and a $u$-GDD$(1^v)$ respectively.
write $[g]=\{0,\dots,g-1\}$. Take $\mathcal{V}_2\times[g]$
as the point set and $\{x\}\times[g]$, $x\in \mathcal{V}_2$, as the $v$ groups
of size $g$. For each $B\in\mathcal B_2$, relabel $(\mathcal{V}_1,\mathcal{G}_1,\mathcal{B}_1)$ on $V(B)\times[g]$ with groups $\{x\}\times[g]$, $x\in V(B)$. Let $\mathcal B_B$ be the resulting family of $T_k$s.
Then we claim $(\mathcal{V}_2\times [g],\{\{x\}\times [g]\mid x\in \mathcal{V}_2\},\bigcup\limits_{B\in \mathcal{B}_2} \mathcal{B}_{B})$ is a $T_k$-GDD$(g^v)$.

For any block in $\bigcup\limits_{B\in \mathcal{B}_2} \mathcal{B}_{B}$, it is isomorphic to $T_k$ because the blocks in $\mathcal{B}_1$ are $T_k$. Consider two points $(x,i)$ and $(y,j)$ in distinct groups, where $x,y\in \mathcal{V}_2$, $x\neq y$, and $i,j\in[g]$. There is a unique $B\in\mathcal B_2$ such that $\{x,y\}\in E(B)$ since $(\mathcal{V}_2,\mathcal{G}_2,\mathcal{B}_2)$ is a $u$-GDD. The edge between $(x,i)$
and $(y,j)$ occurs in exactly one member of $\mathcal{B}_B$ because $(\mathcal{V}_1,\mathcal{G}_1,\mathcal{B}_1)$ is a $T_k$-GDD, hence in exactly one block of $\bigcup\limits_{B\in\mathcal{B}_2}\mathcal{B}_B$.
Thus $(\mathcal{V}_2\times [g],\{\{x\}\times [g]\mid x\in \mathcal{V}_2\},\bigcup\limits_{B\in \mathcal{B}_2} \mathcal{B}_{B})$ gives the required $T_k$-GDD$(g^v)$.
\end{proof}

\begin{proof}[Proof of \cref{thm:1.1}:]
For $(i)$, there exists a $T_{q+1}$-GDD$((q-1)^{q+1})$ by \cref{lemma:3.1}. By \cref{con:1}, there exists a complex ETF$(q^2+1,\frac{(q+2)(q^2+1)}{2})$.

For $(ii)$, there exists a $(q+1)$-GDD$(1^{q^3+1})$ by \cite{CD2007}. Apply \cref{lemma:3.2} with $k=u=q+1$, $g=q-1$, and $v=q^3+1$ to get a $T_{q+1}$-GDD$((q-1)^{q^3+1})$. By \cref{con:1}, there exists an ETF$((q^2-q+1)(q^4-q^3+q+1),\frac{(q^3+2)(q^4-q^3+q+1)}{2})$.

The proofs of $(iii)$ and $(iv)$ are similar to that of $(ii)$. There exist a $(q+1)$-GDD$(1^{\frac{q^{m+1}-1}{q-1}})$ for $m>1$ and a $(q+1)$-GDD$(1^{(q+1)^a})$ when $q+1$ is a prime power and $a>1$ by \cite{CD2007}. Thus there exist a $T_{q+1}$-GDD$((q-1)^{\frac{q^{m+1}-1}{q-1}})$ for every integer $m>1$ and a $T_{q+1}$-GDD$((q-1)^{(q+1)^a})$ for every integer $a>1$ whenever $q+1$ is a prime power.
\end{proof}


The existence results for a $5$-GDD$(1^v)$ yield a necessary and sufficient condition for the existence of a $T_5$-GDD$(3^u)$.

\begin{thm}\label{thm:t5-gdd-existence}
There exists a $T_5$-GDD$(3^u)$ if and only if $u>1$ and $u\equiv 1,5\pmod{20}$.
\end{thm}
\begin{proof}
Since $T_5$ is $6$-regular and has $30$ edges, \cref{lemma:ne} gives $60\mid9u(u-1), 6\mid3(u-1)$.
Thus $u$ is odd and $20\mid u(u-1)$, which implies $u\equiv1,5\pmod{20}$.

Conversely, suppose that $u>1$ and $u\equiv1,5\pmod{20}$. By \cref{lemma:3.1} with $q=4$, there exists a $T_5$-GDD$(3^5)$. Since a $5$-GDD$(1^u)$ exists \cite{Hanani1972}, \cref{lemma:3.2} yields a $T_5$-GDD$(3^u)$.
\end{proof}

\begin{proof}[Proof of \cref{thm:2}:]
By \cref{con:1,thm:t5-gdd-existence}, it follows that there exists a complex ETF$(\frac{u(3u+2)}{5},\frac{(u+1)(3u+2)}{2})$ for any $u>1$ with $u\equiv 1,5\pmod{20}$. When $u=1$, an ETF$(1,5)$ exists trivially.
\end{proof}


We now apply Chan's asymptotic existence theorem \cite{Chan2010} for $G$-GDDs to obtain \cref{thm:ae}.

\begin{proof}[Proof of \cref{thm:ae}:]
Fix an integer $k\geq 3$. By \cite[Theorem~4.1]{Chan2010}, a $T_k$-GDD of type $(k-2)^u$ exists for every sufficiently large odd integer $u$ satisfying $k(k-1)\mid (k-2)u(u-1)$. Applying \cref{con:1} gives the required complex ETF.
\end{proof}


\section{A construction of an ETF$(66,352)$}
In the $(k-1)$-GDD used in \cref{con:1}, each point occurs in either $u$ or $u-1$ blocks. In this section, we construct a complex ETF$(66,352)$ from a $5$-GDD in which each point occurs in either $9$ or $7$ blocks. The difference between the two replication numbers is now $2$, which leads us to use an ETF$(3,9)$ in place of the additional row in \cref{con:1}.
A {\it parallel class} in a $k$-GDD is a family $\mathcal R$ of blocks such that $\{V(B):B\in\mathcal R\}$ partitions the point set. A {\it resolution} is a partition of the block family into parallel classes, and a $k$-GDD is {\it resolvable} if it admits a resolution.

\begin{thm}\label{thm:3.3}
There exists a complex ETF$(66,352)$.
\end{thm}
\begin{proof}
Let $(\mathcal{V},\mathcal{G},\mathcal{A})$ be a
resolvable $4$-GDD$(1^{28})$ \cite{H1972}
and let $\{\mathcal{R}_1,\dots,\mathcal{R}_9\}$
be a resolution of $\mathcal{A}$.  For each $j\in\{1,\dots,9\}$, adjoin a new point $\infty_j$
to the vertex set of each block $C\in\mathcal{R}_j$ and define
$
\mathcal{B}=\bigcup_{j=1}^{9}\{K(V(C)\cup\{\infty_j\})\mid C\in\mathcal{R}_j\}.
$
These blocks form a $5$-GDD$(1^{28}9^1)$ with $\{\infty_1,\ldots,\infty_9\}$
as the group of size $9$. Each pair of original points forms an edge of exactly one original block.
For each $j\in\{1,\dots,9\}$ and each $x\in\mathcal{V}$, there is a unique $C\in\mathcal{R}_j$ with $x\in V(C)$.
Thus each original point is a vertex of $9$ blocks in $\mathcal{B}$, and each new point is a vertex of $7$ blocks.

For each point $x$, if $x\in  \mathcal{V}$, $
\mathbf E_x\in \mathbb{C}^{63\times9}$; if $x\in \{\infty_m\mid 1\leq m\leq 9\}$, $\mathbf E_{\infty_m}\in\mathbb{C}^{63\times7}$. Let $\varphi_m$, $m\in \{1,\dots,9\}$, form an ETF$(3,9)$ satisfying $|\langle \varphi_m,\varphi_{m'}\rangle|=1$ for any $m\neq m'$ and $\lVert \varphi_m\rVert^2=2$ for every $m\in \{1,\dots,9\}$ \cite{R2004}. Let $A=(A_1,\ldots,A_{10})=(a_{ij})\in \mathbb{C}^{9\times 10}$ be obtained from the Fourier matrix of order $10$ by deleting the first all-ones row, and let $B=(B_1,\ldots,B_8)\in \mathbb{C}^{7\times 8}$ be obtained from the Fourier matrix of order $8$ by deleting the first all-ones row.  Thus $\langle A_j,A_{j'}\rangle=\langle B_i,B_{i'}\rangle=-1$ for any $j\neq j'$ and $i\neq i'$, while $\lVert A_j \rVert^2=9$ and $\lVert B_i \rVert^2=7$ for all $j$ and $i$.

We now construct the ETF $\Phi$. Define $\psi_{x,j}=\begin{pmatrix}
\mathbf{0} \\
\mathbf{E}_x A_j
\end{pmatrix}$ for each $x\in \mathcal{V}$, and define $\chi_{\infty_m,i}=\begin{pmatrix}
\varphi_m \\
\mathbf{E}_{\infty_m} B_i
\end{pmatrix}$. The columns of $\Phi$ are $\psi_{x,j}$ for all $x\in\mathcal{V}$ and $1\le j\le 10$, together with $\chi_{\infty_m,i}$ for all $1\le m\le 9$ and $1\le i\le 8$. The number of columns of $\Phi$ is $28\times 10+9\times 8=352$.

We first verify that all columns have the same squared norm. Indeed, $\langle \psi_{x,j},\psi_{x,j}\rangle=\langle \mathbf{E}_x A_j,\mathbf{E}_x A_j\rangle=\langle A_j,A_j\rangle=9$ and $\langle \chi_{\infty_m,i},\chi_{\infty_m,i}\rangle=\langle \varphi_m,\varphi_m\rangle+\langle \mathbf{E}_{\infty_m} B_i,\mathbf{E}_{\infty_m} B_i\rangle=2+\langle B_i,B_i\rangle=9$.

For any $j\neq j'$, $|\langle \psi_{x,j},\psi_{x,j'}\rangle|=|\langle \mathbf{E}_x A_j,\mathbf{E}_x A_{j'}\rangle|=|\langle A_j,A_{j'}\rangle|=|-1|=1$. For any $i\neq i'$, $|\langle \chi_{\infty_m,i},\chi_{\infty_m,i'}\rangle|=|\langle \varphi_m,\varphi_m\rangle+\langle B_i,B_{i'}\rangle|=|2-1|=1$. For any $x\neq x'$ and $j,j'$, $|\langle \psi_{x,j},\psi_{x',j'}\rangle|=|a_{lj}\overline{a_{l'j'}}|=1$ for some $l,l'\in \{1,2,\dots,9\}$. Similarly, $|\langle \psi_{x,j},\chi_{\infty_m,i}\rangle|=1$. For $m\neq m'$ and $i,i'$, $|\langle \chi_{\infty_m,i},\chi_{\infty_{m'},i'}\rangle|=|\langle \varphi_m,\varphi_{m'}\rangle|=1$.

Finally, by the Welch bound, $d\geq \frac{N\times 81}{81+N-1}=66$, while the number of rows is $66$, so $d\le 66$. Consequently, $\Phi$ is an ETF$(66,352)$.
\end{proof}



\section{Further discussion}

We first compare the parameters obtained in \cref{con:1} with those of Steiner and Tremain ETFs. A $T_{k_1}$-GDD$((k_1-2)^{u_1})$ yields a complex ETF with parameters
$$
(d,N)=\left(\frac{u_1((k_1-2)u_1+2)}{k_1},
\frac{(u_1+1)((k_1-2)u_1+2)}{2}\right).
$$
A $k_2$-GDD$(1^{(k_2-1)u_2+1})$ yields a Steiner ETF with parameters
$$
(d,N)=\left(\frac{u_2((k_2-1)u_2+1)}{k_2},
(u_2+1)((k_2-1)u_2+1)\right)
$$
by \cite[Theorem~1]{FM12}. Comparing the two parameter pairs, we see that they coincide if and only if $u_1=u_2$ and $k_1=2k_2$. Thus, for even $k$, the parameters in \cref{con:1} coincide with those of a Steiner ETF whenever a $\frac{k}{2}$-GDD$(1^{(\frac{k}{2}-1)u+1})$ exists.

A Tremain ETF constructed from a Steiner triple system on $v$ points has parameters $(\frac{v(v+2)}3,\frac{(v+1)(v+2)}2)$ \cite[Theorem~3.1]{FJ18}. These coincide with the parameters in \cref{con:1} if and only if $u=v$ and $k=3$.

Hence, for odd $k>3$, neither the Steiner nor the Tremain construction yields the parameters in \cref{con:1}. For example, taking $\alpha=2$ and $\alpha=3$ in \cref{thm:1.1}(i) gives complex ETFs with parameters $(17,51)$ and $(65,325)$, corresponding to $k=5$ and $k=9$, respectively.

We next consider whether the ETFs obtained in \cref{con:1} can be real. If a real ETF$(d,N)$ exists with $1<d<N-1$ and $N\neq2d$, then $N$ is even \cite[Corollary~16]{exist}. Suppose that $k$ is odd and $u\equiv1\pmod4$. Since $u>1$, we have $u\ge5$. The parameters in \cref{con:1} satisfy $1<d<N-1$ and $\frac{N}{d}=\frac{k(u+1)}{2u}\neq2$. Both $\frac{u+1}{2}$ and $(k-2)u+2$ are odd, so $N=\frac{(u+1)((k-2)u+2)}2$ is odd. Thus no real ETF with these parameters exists. In particular, if $k\equiv1\pmod4$, then $4\mid(k-2)u(u-1)$ by \cref{lemma:ne}. Since $k-2$ and $u$ are odd, $u\equiv1\pmod4$, and the same conclusion holds.

For odd $k>3$, the first open case in order of increasing $N$ is the existence of a $T_7$-GDD$(5^{15})$. Together with a real Hadamard matrix of order $8$, such a design would yield a real ETF$(165,616)$ by \cref{con:1}.

We also consider centroidal symmetry for the ETFs obtained in \cref{con:1}.
\begin{defi}{\rm(\cite[Definition~3.2]{FJMPW18})}\label{def:centroidal}
Let $\Phi=(\Phi_1,\ldots,\Phi_N)$ be an ETF. Then $\Phi$ is centered if $\Phi\mathbf1=\mathbf0$ and axial if $\mathbf1\in\operatorname{Im}(\Phi^*)$.
\end{defi}

\begin{thm}\label{thm:axial}
Every ETF obtained in \cref{con:1} can be made axial by multiplying its columns by suitable unimodular scalars.
\end{thm}
\begin{proof}
Let $\Phi=(\Phi_1,\ldots,\Phi_N)$ be the matrix obtained in \cref{con:1}, where $\Phi_j$ is its $j$-th column for $1\le j\le N$. Fix $y_1\in G_u$ and define the column vector $w=\binom{1}{\mathbf E_{y_1}\mathbf1}\in\mathbb C^{b+1}$. We show that all entries of $w^*\Phi$ are unimodular.

If $x\in\mathcal V\setminus G_u$, then $x$ and $y_1$ belong to distinct groups of the resulting GDD. By \cref{lemma:Ev}, $w^*\Phi_x=\mathbf1\mathbf E_{y_1}^*\mathbf E_xL$ is a row of $L$, whose entries are unimodular. If $x=y_1$, then $w^*\Phi_{y_1}=\mathbf1+\sum_{i=2}^{\frac{u+1}{2}}(H_i-H_i)=\mathbf1$. Finally, if $x\in(G_u\cup\{\infty\})\setminus\{y_1\}$, then $x$ and $y_1$ belong to the same group. Thus $\mathbf E_{y_1}^*\mathbf E_x=\mathbf0$ by \cref{lemma:Ev}, and $w^*\Phi_x$ is an all-ones row vector.

Hence $|w^*\Phi_j|=1$ for $1\le j\le N$. Define $\Psi=(\Psi_1,\ldots,\Psi_N)$ by $\Psi_j=\overline{w^*\Phi_j}\Phi_j$. Multiplying columns by unimodular scalars preserves equiangularity and tightness \cite{FM2016}, so $\Psi$ is an ETF with the same parameters as $\Phi$. Moreover, $\Psi_j^*w=|w^*\Phi_j|^2=1$ for every $1\le j\le N$. Hence $\Psi^*w=\mathbf1$, and $\Psi$ is axial by \cref{def:centroidal}.
\end{proof}

Finally, we return to the existence conjecture mentioned in the introduction. Fickus and Jasper \cite[Conjecture~5.1]{FJ19} conjectured that, for $N>2d>2$, an ETF$(d,N)$ exists if and only if $N=d^2$, $\frac{d(d-1)}{N-1}\in\mathbb Z$, or $(d,N)$ is positive or negative. By \cite[Definition~1.1 and Theorem~3.1]{FJ19}, if $(d,N)$ is positive or negative, then
$$
K=\frac{N}{d+L\sqrt{d(N-d)/(N-1)}}
$$
is an integer, where $L=1$ in the positive case and $L=-1$ in the negative case.

We show that \cref{thm:1.1}(i) provides an infinite family of counterexamples to the necessity of these conditions. Let $q=2^\alpha$ for some integer $\alpha\ge2$, and let $d=q^2+1$ and $N=\frac{(q+2)(q^2+1)}2$. Then $2d<N<d^2$. Moreover,
$$
\frac{d(d-1)}{N-1}=\frac{2q(q^2+1)}{(q+1)^2}\notin\mathbb Z,
$$
since $2q(q^2+1)\equiv-4\pmod{q+1}$ and $q+1\ge5$. Substituting $d$ and $N$ into the expression for $K$ gives
$$
K=\frac{(q+1)(q+2)}{2(q+1+L)}
=\begin{cases}
\displaystyle\frac{q+1}{2},&L=1,\\[6pt]
\displaystyle\frac{q+3}{2}+\frac{1}{q},&L=-1.
\end{cases}
$$
If $L=1$, then $2K=q+1$ is odd since $q$ is even. If $L=-1$, then $2K=q+3+\frac{2}{q}$ is not an integer since $q\ge4$. Thus $K\notin\mathbb Z$ in either case. Therefore, the ETFs in \cref{thm:1.1}(i) with $\alpha\ge2$ form an infinite family of counterexamples to \cite[Conjecture~5.1]{FJ19}.

\section*{Acknowledgements}
\noindent H. Cao's research was supported by the National Natural Science Foundation of China (Grant No. 12471313).

\section*{Conflicts of Interest Statement}
\noindent The authors declare no conflicts of interest.

\section*{Data Availability Declaration}
Data availability is not applicable to this article, as no new data were created or analyzed in this theoretical study.

\end{document}